\documentclass{article}
\usepackage{amsmath, amsthm, amssymb}
\usepackage[margin=0.8in]{geometry}
\usepackage{parskip}
\usepackage{hyperref}
\usepackage{graphicx} 
\usepackage{xcolor}
\usepackage{subcaption}
\usepackage{algpseudocode}
\usepackage{tkz-graph}
\usetikzlibrary{decorations.markings}
\tikzset{middlearrow/.style={
        decoration={markings,
            mark= at position 0.5 with {\arrow{#1}} ,
        },
        postaction={decorate}
    }
}

\newtheorem{lemma}{Lemma}
\newtheorem{cor}[lemma]{Corollary}
\newtheorem{theorem}[lemma]{Theorem}

\newtheorem{definition}[lemma]{Definition}

\newcommand{\bk}{\backslash}
\title{Recognizing $3$-uniform Hypergraphs arising from Tournaments}

\usepackage{authblk}

\author[1]{Lila Crew}
\author[1]{Yun Xing\thanks{Emails: (lcrew, y39xing)@uwaterloo.ca \\
We acknowledge the support of the Natural Sciences and Engineering Research Council of Canada (NSERC), [funding reference number RGPIN-2022-03093].
Cette recherche a \'et\'e financ\'ee par le Conseil de recherches en sciences naturelles et en g\'enie du Canada (CRSNG), [num\'ero de r\'ef\'erence RGPIN-2022-03093].}
}

\affil[1]{University of Waterloo, Department of Combinatorics and Optimization, Waterloo, Canada}

\date{\today}

\begin{document}

\maketitle

\begin{abstract}
    Much of the structure of a tournament is captured by knowing which triples of its vertices form $3$-cycles. This structure may be viewed as a $3$-uniform hypergraph, or $3$-graph; it is then a natural question to ask which $3$-graphs $H$ arise from tournaments in this way. This question has been well-studied, including an iterative constructive method for determining if a given $H$ is realizable by a tournament.

    In this paper, we study this question by focusing on certain ``very connected" components of $3$-graphs, using a stronger notion of connectivity under which hyperedges must share $2$ vertices in common. This way, when attempting to assign arcs between vertices of $H$ to form a tournament, we may assign arcs to each ``very connected" component at once. 

    We study the structure of these components within a $3$-graph in terms of primality, showing in particular that maximal such components form strong homogeneous sets. From this and related results, we derive a polynomial-time algorithm for determining whether a given $3$-graph $H$ is realizable as the $3$-cycles of a tournament. 
\end{abstract}

\section{Introduction}

Throughout this paper, we will be working with directed graphs, or \textbf{digraphs}, denoted by $D = (V,A)$, where $V$ is the \emph{vertex set} of $D$, and $A$ is the set of \emph{arcs} of $D$, which are ordered pairs of vertices (our digraphs will not contain parallel edges or loops unless otherwise specified). We will use standard terminology and notation on digraphs as found in e.g. \cite{bang-jensenbook}. In particular, we use \emph{cycle} to mean directed cycle unless otherwise specified.

We highlight some specific common terms. We will often denote an arc in the form $v_1v_2$ for $v_1,v_2 \in V(D)$, and for such an arc $v_1$ is the \emph{tail}, and $v_2$ is the \emph{head}. Given $X,Y$ distinct subsets of $V(D)$, we say that $X$ is \emph{in-complete to $Y$} if for every $x \in X$ and $y \in Y$, we have $xy \in A(D)$, and we write this as $X \Rightarrow Y$. In the same situation, we say that $Y$ is \emph{out-complete from $X$}. A digraph $D$ is called \textbf{transitive} if whenever $ab, bc \in A(D)$, we have $ac \in A(D)$.

A digraph with \emph{at most} one arc between every pair of vertices is called an \textbf{oriented graph}. Note that transitive oriented graphs contain no cycles. A digraph with \emph{at least} one arc between every pair of vertices is called \textbf{semicomplete}. Our primary focus will be on \textbf{tournaments}, which are digraphs with \textit{exactly} one arc between every pair of vertices. 

Note that if a tournament $T$ contains a cycle $C$ of length longer than $3$, then every chord of $C$ induces a smaller cycle; thus, the set of $3$-cycles of $T$ contains, in a natural sense, all of the information about how strongly connected $T$ is. To this end, it is natural to capture this information about $T$ with a suitable object.

A $3$-uniform hypergraph, or \textbf{$3$-graph} is denoted $H = (V,E)$, where $V$ is the set of vertices, and $E$ consists of three-element subsets of $V$. Given a tournament $T$, we denote by $c_3(T)$ the $3$-graph $H$ with $V(H) = V(T)$, and where $E(H)$ consists exactly of all triples of vertices of $V(T)$ that induce a $3$-cycle. We may call $c_3(T)$ the \textbf{$c_3$-structure of $T$}; conversely, if $H$ is a $3$-graph such that $H = c_3(T)$ for a tournament $T$, we say that $T$ is a \textbf{realization} of $H$. Various relationships between $T$ and its $c_3$-structure have been studied; to explain further, we introduce a few additional definitions. 

A \textbf{module} or \emph{homogeneous set} $M$ of a digraph $D$ is a subset $M \subseteq V(D)$ such that for every $v \in V(D) \backslash M$, we have either $vm \in A(D)$ for every $m \in M$ or $vm \notin A(D)$ for every $m \in M$, and analogously for the arcs $mv$. That is, every vertex outside of $M$ is in-adjacent to all or none of $M$, and is out-adjacent to all or none of $M$. 

In the case of tournaments, for a module $M$ every vertex of $V(T) \bk M$ is either in-complete to $M$, or out-complete from $M$. An equivalent definition for tournaments is that a module $M$ of a tournament $T$ is a subset $M \subseteq V(T)$ such that if $v \in V(T)$, $v_1,v_2 \in M$ and $v_1 \rightarrow v \rightarrow v_2$, then $v \in M$.\footnote{Modules in tournaments are also called intervals in some of the literature, e.g. \cite{c3structure}.} 

Likewise, we say a \textbf{module} or \emph{homogeneous set} of a $3$-graph $H$ is a subset $M \subseteq V(H)$ such that for each $e \in E(H)$ we have
\begin{itemize}
    \item $|e \cap M| \neq 2$, and
    \item If $|e \cap M| = 1$ and $v$ is the vertex in $e \cap M$, then for each $m \in M \bk v$, we have $(e \bk v)\cup m \in E(H)$\footnote{Note that this definition is more restrictive than the standard definition of a module in a hypergraph.}.
\end{itemize}

It is straightforward to see that the empty set, sets containing a single vertex, and the entire vertex set are always modules. A module of either a tournament or a $3$-graph that fits none of these criteria is called a \textbf{non-trivial module}. A tournament or a $3$-graph that contains no non-trivial modules is called \textbf{prime}.

\begin{figure}[hbt]
\begin{center}
  \begin{tikzpicture}[scale=1.5]
    \node[label=below:{$a$}, fill=black, circle] at (0, 0)(1){};
    \node[label=below:{$b$}, fill=black, circle] at (1, 0)(2){};
    \node[label=above:{$c$}, fill=black, circle] at (1, 1)(3){};
    \node[label=above:{$d$}, fill=black, circle] at (0, 1)(4){};

    \draw[->, black, thick] (3) -- (1);
    \draw[->, black, thick] (2) -- (3);
    \draw[->, black, thick] (1) -- (2);
    \draw[->, black, thick] (4) -- (3);
    \draw[->, black, thick] (1) -- (4);
    \draw[->, black, thick] (4) -- (2);

    \node[label=below:{$a$}, fill=black, circle] at (2, 0)(5){};
    \node[label=below:{$b$}, fill=black, circle] at (3, 0)(6){};
    \node[label=above:{$c$}, fill=black, circle] at (3, 1)(7){};
    \node[label=above:{$d$}, fill=black, circle] at (2, 1)(8){};

    \draw[red, thick] (8) -- (5);
    \draw[red, thick] (8) -- (7);
    \draw[red, thick] (5) to[bend left=20] (7);
    \draw[blue, thick] (6) -- (5);
    \draw[blue, thick] (6) -- (7);
    \draw[blue, thick] (5) to[bend right=20] (7);

  \end{tikzpicture}
\end{center}
\label{fig:rel2}
\caption{A tournament $T$ on four vertices, and the corresponding hypergraph $c_3(T)$ with hyperedges $abc$ and $adc$. The set $\{b,d\}$ of vertices is a nontrivial (maximal strong) module in both $T$ and $c_3(T)$, so neither are prime.}
\end{figure}
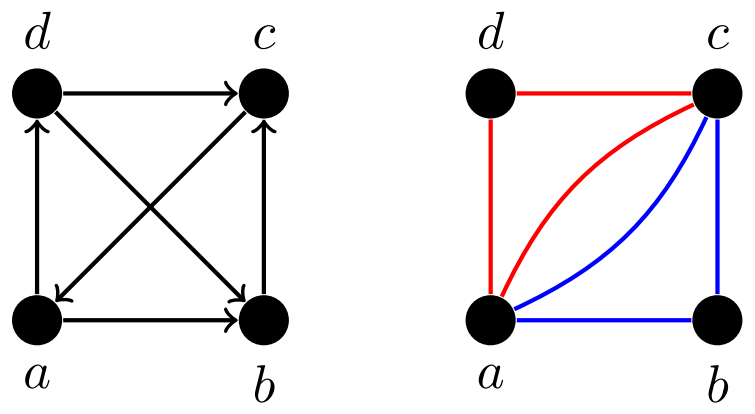

In both settings, it is straightforward to verify that if $M$ and $N$ are modules, then $M \cap N$ is a module, and furthermore if $M \cap N \neq \emptyset$, then $M \cup N$ is a module as well. This motivates that a module $M$ is called a \textbf{strong module} if for every other module $N$ of the tournament or $3$-graph, either $M \cap N = \emptyset$, $M \subseteq N$, or $N \subseteq M$. A strong module $M$ is a \textbf{maximal strong module} if there is no module other than the entire vertex set that properly contains $M$.

Both definitions of a module $M$ are analogous to the corresponding notion of modules in regular graphs, as a subset $M$ of the vertex set that ``looks indistinguishable" to the rest of the graph. This is useful for decomposing these objects into smaller components.

When $M$ is a module of a digraph $D$, we denote by $D/M$ the digraph formed by replacing $M$ with a single vertex $m$, and replacing the arcs of the form $\{vm': v \in V(D) \backslash M, m' \in M\}$ with the single arc $vm$ (and likewise for the arcs $m'v$). When a digraph has multiple disjoint modules $M_1, \dots, M_k$, we denote by $D/\{M_1, \dots, M_k\}$ the digraph formed applying the above operation sequentially (or simultaneously) to all of these modules\footnote{An analogous operation exists for $3$-graphs, but we will not need it for this paper.}.

\begin{figure}[hbt]
\begin{center}
  \begin{tikzpicture}[scale=1.5]
    \node[label=below:{$a$}, fill=black, circle] at (0, 0)(1){};
    \node[label=below:{$b$}, fill=black, circle] at (0.5, 0.5)(2){};
    \node[label=above:{$c$}, fill=black, circle] at (1, 1)(3){};

    \draw[->, black, thick] (3) to[bend right=35] (1);
    \draw[->, black, thick] (2) -- (3);
    \draw[->, black, thick] (1) -- (2);
    
  \end{tikzpicture}
\end{center}
\label{fig:con}
\caption{Tournament $T$ from Figure 1 after contracting the module $\{b,d\}$ to the single vertex $b$ (notated $T/\{b,d\}$).}
\end{figure}
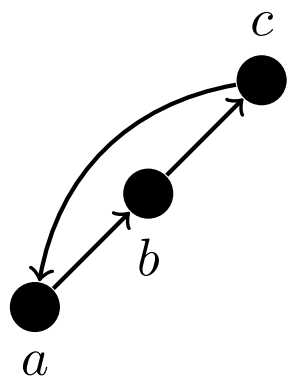

Modules play a very important role in understanding the $c_3$-structure of tournaments. One of the earliest results in this direction is from 2004, due to Boussa{\"\i}ri, Ille, Lopez, and Thomass{\'e} \cite{c3structure}.

\begin{theorem}[\cite{c3structure}]\label{thm:c3inversion}
    Two tournaments $T$ and $T'$ on the same vertex set have $c_3(T) = c_3(T')$ (that is, the same \emph{vertex-labelled} $c_3$-structure) if and only if $T'$ can be reached from $T$ by choosing a sequence $M_1, \dots, M_k$ of distinct modules of $T$, and iteratively switching the direction of all arcs contained in each $M_i$ (or equivalently, switching the direction of all arcs contained in an odd number of the $M_i$).

    In particular, the $c_3$-structure of a prime tournament is unique up to switching the direction of every arc in the tournament.
\end{theorem}

A further natural question is if there is a nice characterization of which $3$-graphs are realizable by a tournament. It is straightforward to check that the ratio of tournaments on $n$ vertices to $3$-graphs on $n$ vertices approaches $0$ as $n \rightarrow \infty$, so such a condition would apparently have to be fairly stringent.

Boussa{\"\i}ri, Chergui, Ille, and Zaidi \cite{modular} give one sort of characterization in terms of primality. From the definitions, it may be directly that if $T$ is a tournament and $c_3(T)$ its corresponding $3$-graph, then a module of $T$ is also a module of $c_3(T)$; however, the converse is not generally true. Nonetheless, Boussa{\"\i}ri et. al. show that things work more nicely when we restrict to \textit{strong} modules.

\begin{theorem}[\cite{modular}, Theorems 11, 12, and 13]\label{thm:strong_modules}
    If $T$ is a tournament and $c_3(T)$ its corresponding $3$-graph, then $T$ and $c_3(T)$ have the same strong modules. As a result, $T$ is prime if and only if $c_3(T)$ is prime.

    Furthermore, a $3$-graph $H$ is realizable by a tournament if and only if for every $W \subseteq V(H)$ such that $H[W]$ is prime, we have that $H[W]$ is realizable (recall that $H[W]$ is the $3$-subgraph of $H$ induced by the vertices of $W$).
\end{theorem}

This reduces the question of characterization, in a natural sense, to prime $3$-graphs. Boussa{\"\i}ri et. al. \cite{modular} complete their characterization by determining exactly which prime $3$-graphs are critical (in the sense that deleting any vertex gives a non-prime $3$-graph) and realizable, and giving a method for determining if a non-critical prime $3$-graph is realizable by deleting a vertex so that the resulting $3$-graph is still prime, and giving a structural condition to determine if (and how) a realization of the vertex-deleted graph can be extended to one of the larger  graph.

Practically, there are difficulties with applying the above results to specific $3$-graphs. Given a non-critical prime $3$-graph, it is not clear that there is an efficient way either to select a vertex to delete that retains primality, nor to apply the algorithm to determine if there is an extension of the ``base" realization attained after deleting sufficiently many vertices to reach a $3$-graph in one of the critical realizable families.

In this paper, our main result is a simple, efficient algorithm for determining if a $3$-graph is realizable.

\begin{theorem}\label{thm:main_result}
    Let $H$ be a $3$-uniform hypergraph. We may determine in polynomial time in $|V(H)|$ if $H$ is realizable by a tournament.
\end{theorem}

Our main tool is the notion of \textbf{very connected} $3$-subgraphs of $H$, formed by applying something similar in style to the block decomposition of a normal graph.

\begin{definition}\label{def:very_connected}
    Given a $3$-graph $H$, define its \textbf{strong line graph} $SL(H)$ to be the (normal) graph whose vertices are $E(H)$, and where two elements of $E(H)$ are joined by an edge if and only if they share \textbf{two vertices} in common.

A $3$-graph $H$ is called \textbf{very connected} if it is connected, and $SL(H)$ is connected (or $H$ is the $3$-graph with a single vertex).

\end{definition}

\begin{figure}[hbt]
\begin{center}
  \begin{tikzpicture}[scale=1.5]
    
    \node[label=below:{$a$}, fill=black, circle] at (2, 0)(5){};
    \node[label=below:{$b$}, fill=black, circle] at (3, 0)(6){};
    \node[label=above:{$c$}, fill=black, circle] at (3, 1)(7){};
    \node[label=above:{$d$}, fill=black, circle] at (2, 1)(8){};
    \node[label=above:{$e$}, fill=black, circle] at (2.5, 2)(9){};

    \draw[red, thick] (8) -- (5);
    \draw[red, thick] (8) -- (7);
    \draw[red, thick] (5) to[bend left=20] (7);
    \draw[blue, thick] (6) -- (5);
    \draw[blue, thick] (6) -- (7);
    \draw[blue, thick] (5) to[bend right=20] (7);  
    \draw[green, thick] (8) to[bend left=30] (7);
    \draw[green, thick] (7) -- (9);
    \draw[green, thick] (8) -- (9);

    \node[label=below:{$abc$}, fill=blue, circle] at (5, 0)(i){};
    \node[label=right:{$acd$}, fill=red, circle] at (5, 1)(ii){};
    \node[label=above:{$cde$}, fill=green, circle] at (5, 2)(iii){};

    \draw[black, thick] (i) -- (ii);
    \draw[black, thick] (iii) -- (ii);
    
  \end{tikzpicture}
\end{center}
\label{fig:veryconnected}
\caption{The $3$-graph $H$ with edges $abc, acd, cde$, and corresponding strong line graph $SL(H)$. Note that $abc$ and $cde$ are non-adjacent in $SL(H)$, as these edges share only one vertex in $H$. The $3$-graph $H$ is nonetheless very connected.}
\end{figure}
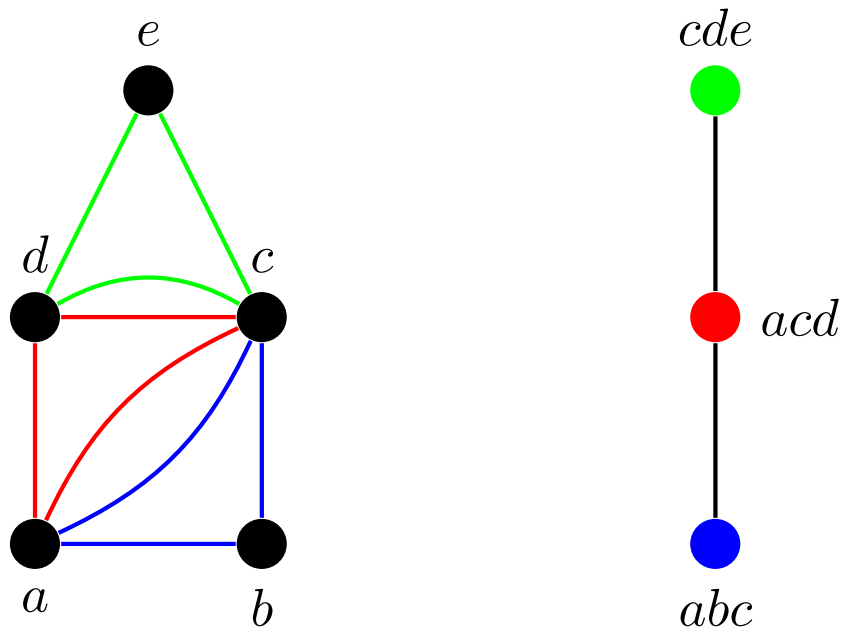

It turns out that the vertex set of a maximal very connected $3$-subgraph of a $3$-graph $H$ is a strong module of $H$. In Section 2 we prove this and other fundamental properties of very connected $3$-subgraphs, culminating in the following result that (along with Theorem \ref{thm:strong_modules}) allows us to reduce our question of realization to the case where $H$ is itself very connected.

\begin{theorem}\label{thm:uniqueprime}
    In a prime tournament $T$ with at least three vertices, $c_3(T)$ consists of a single very connected component, and this component is spanning.
\end{theorem}

This leads, in Section 3, to the original motivation for the definition of very connected in the context of determining if a $3$-graph is realizable: a simple way to try to construct a tournament $T$ realizing a $3$-graph $H$ is to start by directing an arc arbitrarily within any hyperedge of $H$, inducing the direction of all arcs in that $3$-cycle, and propagating along all other reachable hyperedges, which correspond to connected componenets of $SL(H)$. Thus, when $H$ is very connected, this prescribes the direction of all arcs with both endpoints in any hyperedge. 

Assuming this initial step does not result in a contradiction, determining if the rest of $T$ may be constructed consistently is asking if we can define all other arcs without creating any additional ($3$-)cycles. The obvious place to start is to take any three-vertex paths $a \rightarrow b \rightarrow c$ induced by the above, adding the arcs $a \rightarrow c$, and repeating until no more arcs can be added in this way. This creates a quasi-transitive digraph that ``realizes" $H$, and from here we are able to apply a classical decomposition theorem of Bang-Jensen and Huang \cite{bang-jensen} for such digraphs to efficiently either complete the realization, or determine that it fails, giving the proof of Theorem \ref{thm:main_result}.

Finally, in Section 4 we initiate research towards providing a descriptive characterization of which $3$-graphs $H$ are realizable in terms of their strong line graph $SL(H)$. In particular, we consider which very connected $3$-graphs at least make it through the first step of the above algorithm without contradiction.

\begin{definition}\label{def:internally_realizable}

Let $H$ be a very connected $3$-graph. We say that $H$ is \textbf{internally realizable} if directing an arc between two vertices of a hyperedge of $H$, and propagating to give a direction to every arc contained in a hyperedge, does not result in either ever assigning both directions to any such arc, or in creating a $3$-cycle that is not an edge of $H$.
    
\end{definition}

Our primary result in this direction is relating internally realizable $3$-graphs to graph colouring. Given a planar representation $\mathcal{H}$ of $H$, we can define a refined strong line graph $SL(\mathcal{H})$ with the same vertex set and edges as $SL(H)$ but with signs on the edges. We may then apply known results on signed colouring, from which the following result arises quite naturally (for brevity, we postpone the precise construction and definitions to Section 4).

\begin{theorem}\label{thm:signed_colouring}

Let $H$ be a very connected $3$-graph. For any planar representation $\mathcal{H}$ of $H$, if $H$ is internally realizable, then $SL(\mathcal{H})$ is signed $2$-colourable.
    
\end{theorem}

Finally, we give an example showing that an internally realizable very connected $3$-graph $H$ need not be fully realizable by a tournament, leaving off with the open question of whether there is a similarly nice result for when such a full realization is possible.

\section{Very Connected $3$-graphs}

We use the definitions given in Section 1. Additionally, as shorthand we will say that a tournament $T$ is very connected if (and only if) $c_3(T)$ is very connected. Given very connected $3$-graphs $H$ and $J$, it is straightforward to see that the disjoint union $H \sqcup J$ is realizable if and only if $H$ and $J$ are both realizable, since we may direct all arcs between $H$ and $J$ towards e.g. $H$ without creating additional cycles. Thus, we will generally restrict our analysis to connected $3$-graphs.

However, it is possible that joining a pair of realizable very connected $3$-graphs at a single vertex may or may not result in a realizable $3$-graph. For example, consider the $3$-graph $H$ with vertex set $\{1,2,3,4,5\}$ and edge set $\{\{1,2,3\},\{1,4,5\},\{2,4,5\},\{3,4,5\}\}$. Then it is straightforward to verify that $H$ is realizable and consists of two very connected and realizable $3$-subgraphs joined at a vertex. However, the subgraph $H'$ of $H$ consisting only of the edges $\{\{1,2,3\},\{3,4,5\}\}$ consists of two realizable very connected $3$-graphs joined at a vertex, but $H'$ is not realizable, as any tournament containing those two $3$-cycles necessarily contains at least one other $3$-cycle.

Given a $3$-graph $H$ and a $3$-subgraph $J \subseteq H$, we say that $J$ is a \textbf{maximal} very connected $3$-subgraph (in $H$) if there is no very connected $3$-subgraph $L$ of $H$ such that $E(L)$ strictly contains $E(J)$. It is clear that the set of non-singleton maximal very connected $3$-subgraphs of $H$ partitions the edges of $H$; however, it is possible for a vertex to belong to multiple maximal very connected $3$-subgraphs.

\begin{lemma}\label{lem:stronghom}    Let $T$ be a tournament, and let $H$ be a maximal very connected $3$-subgraph of $c_3(T)$. Then $V(H)$ is a strong module in $T$.
\end{lemma}

Note that the analogous statement replacing $c_3(T)$ with a general $3$-graph does not hold; the $3$-graph $H$ with $V(H) = \{1,2,3,4,5\}$ and $E(H) = \{\{1,2,3\}\{3,4,5\}\}$ has maximal very connected $3$-subgraphs that are not modules. 

\begin{proof}
    We first prove that $V(H)$ is a module of $T$. Suppose otherwise, that $H$ is as given but $V(H)$ is not a module. The claim is obvious if $|V(H)| = 1$, so we may assume $|V(H)| > 1$. Then there exist $u,v \in V(H)$ and $w \in V(T) \backslash V(H)$ such that $uw, wv \in A(T)$.

    Suppose first that $u$ and $v$ share a hyperedge in $H$ with a vertex $x$. Then since $w \notin V(H)$ and $H$ is very connected and maximal with this property, we must have $uv \in A(T)$. Then since $u,v,$ and $x$ share a hyperedge we must also have $vx, xu \in A(T)$. But then $uwvx$ is a directed $4$-cycle, so regardless of whether $wx$ or $xw$ is in $A(T)$, there is a directed $3$-cycle containing $w$ and two vertices of $H$, contradicting that $H$ is a maximal very connected component.

    So we may assume that $u$ and $v$ do not share a hyperedge in $H$. Since $H$ is very connected, there exists a path between $u$ and $v$ of the form $x_0 = u,h_1,x_1,h_2,x_2,\dots,h_k,x_k = v$, where each $h_i$ is a hyperedge such that adjacent hyperedges share two vertices. This implies that in the tournament, there exists a directed path from $v$ to $u$, using vertices $v, y_1, y_2, \dots, y_k = u$. Since $w \notin V(H)$, but $wv, vy_1 \in A(T)$, we must have $wy_1 \in A(T)$, since $v$ and $y_1$ share a hyperedge in $H$. Then, we have $wy_1$ and $y_1y_2 \in A(T)$, so again, we must have $wy_2 \in A(T)$. Continuing in this way we eventually require $wy_k = wu \in A(T)$, contradicting that $uw \in A(T)$.

    Thus, $V(H)$ is indeed a module in $T$. Now, we show that $V(H)$ is strong.
    
    Suppose that $M$ is another module of $T$ such that $V(H) \cap M$ is nonempty, but neither $M \subseteq V(H)$ nor $V(H) \subseteq M$ holds. Then there exist $h \in V(H) \bk M$, $ m \in M \bk V(H)$, and $x \in V(H) \cap M$.

    Suppose without loss of generality that $hm \in A(T)$ (the other case is symmetric). Then since $M$ is a module, also $hx \in A(T)$.

    Since $H$ is very connected, there exists a directed path from $x$ to $h$ within $H$; let $s$ be the last vertex of this path in $V(H) \cap M$ (it is possible that $s$ is $x$), and let $t \in V(H) \bk M$ be the next vertex in the path after $s$ (it is possible that $t$ is $h$). 

    Then $st \in A(T)$ along the path, so since $M$ is a module also $mt \in A(T)$. But then $mt \in A(T)$ and $hm \in A(T)$, contradicting that $V(H)$ is a module. It follows that our assumption about the existence of $M$ was wrong, so $V(H)$ is a strong module. 
\end{proof}

\begin{cor}\label{cor:primevc}
    If $T$ is a prime tournament with at least three vertices, then every maximal very connected $3$-subgraph of $c_3(T)$ is spanning.
\end{cor}

\begin{proof}
Any tournament $T$ with at least three vertices that is prime must contains a cycle (since a transitive tournament is clearly not prime), and so $c_3(T)$ contains at least one hyperedge. Since $T$ is prime, and hyperedges contain more than one vertex, a maximal very connected component containing this edge must contain all vertices of $T$ by the previous lemma.
\end{proof}

Note that the converse is false; the tournament in Figure 1 is very connected, but is not prime.

It is natural to ask if the vertex set of a maximal very connected $3$-subgraph of $c_3(T)$ forms a \emph{maximal} strong module of $T$; however, this is not generally true. Consider a tournament consisting of disjoint very connected subtournaments $W$ and $X$, as well as two additional vertices $y$ and $z$, with arc set $A(W) \cup A(X) \cup \{wx: w \in W, x \in X\} \cup \{yw: w \in W\} \cup \{wz: w \in W\} \cup \{yx: x \in X\} \cup \{xz: x \in X\} \cup zy$. 
Then it is straightforward to verify that $V(W)$ and $V(X)$ are both maximal very connected subgraphs of $c_3(T)$, hence both strong modules of $T$, but they are both contained in the maximal strong module $V(W) \cup V(X)$. Furthermore, $V(W) \cup V(X)$ does not induced a very connected $3$-subgraph of $c_3(T)$, illustrating that a maximal strong module of a tournament need not induce a very connected subtournament. 

However, it is nonetheless possible to decompose a tournament $T$ into very connected components in a natural way.

We require a corollary of Lemma \ref{lem:stronghom}.

\begin{lemma}\label{lem:maxVCunique}
    Suppose $T$ is a tournament with $x \in V(T)$. If $H_1$ and $H_2$ are maximal very connected $3$-subgraphs of $c_3(T)$ containing $x$, then either $V(H_1) \subseteq V(H_2)$ or $V(H_2) \subseteq V(H_1)$. 
\end{lemma}

\begin{proof}
    By Lemma \ref{lem:stronghom}, we have that $V(H_1)$ and $V(H_2)$ are strong modules of $T$ with non-empty intersection, so the conclusion follows.
\end{proof}

Thus, given a vertex $x \in V(T)$, we can find a maximal very connected $3$-subgraph $H$ of $c_3(T)$ containing $x$ whose vertex set contains that of all other such $3$-subgraphs; we would like to take the vertex sets of these subgraphs as our partition of $V(T)$. There is still a subtle point here, which is that is not clear yet whether a tournament can admit two distinct very connected spanning $3$-subgraphs (in which case $H$ may not be unique). We show that this is in fact impossible.

\begin{lemma}\label{lem:twospan}
    If $T$ is a tournament, then $c_3(T)$ admits at most one spanning maximal very connected $3$-subgraph.
\end{lemma}

\begin{proof}
    Suppose otherwise, and let $H_1$ and $H_2$ be two distinct spanning maximal very connected $3$-subgraphs of $T$. Let $x \in V(T)$ be fixed. Let $h_1 \in E(H_1)$ and $h_2 \in E(H_2)$ be hyperedges containing $x$. Since $h_1$ and $h_2$ cannot intersect at a vertex other than $x$, we may assume that there are vertices $a_1,a_2,b_1,b_2 \in V(T)$ such that $a_1a_2x = h_1$ and $b_1b_2x = h_2$. Without loss of generality let $a_1x, xa_2, a_2a_1 \in A(T)$, and let $xb_1, b_1b_2, b_2x \in A(T)$.

    Then $a_1x, xb_1 \in A(T)$, so in order for $H_1$ and $H_2$ to remain distinct very connected components, we require $a_1b_1 \in A(T)$. Similarly, because of $b_2x$ and $xa_2$, we must have $b_2a_2 \in A(T)$.

    We now consider what arc is between $a_1$ and $b_2$; without loss of generality, assume $a_1b_2 \in A(T)$ (the other case is analogous, with the roles of the $a_i$ and $b_i$ switched later in the proof). Then $a_1b_2a_2 \in E(c_3(T))$, so we must have $a_1a_2b_2 \in E(H_1)$. 
    
    Now, we cannot have $a_2b_1 \in A(T)$, since if so then $a_2b_1b_2 \in E(c_3(T))$ and would unify $H_1$ and $H_2$, contradicting that these are distinct maximal very connected $3$-subgraphs. Therefore, it must be the case that $b_1a_2 \in A(T)$, so $a_1a_2b_1 \in E(c_3(T))$, and also $a_1a_2b_1 \in E(H_1)$.

    Thus, all arcs among $a_1,a_2,b_1,b_2,x$ have been determined, and in particular all $3$-cycles and therefore all hyperedges among these five vertices, as shown in Figure 4. Note that the only hyperedge of $H_2$ containing three of these five vertices is $b_1b_2x$, and in particular that $a_1$ is an in-neighbour of each of $b_1,b_2,x$, and that $a_2$ is an out-neighbour of each of $b_1,b_2,x$.

    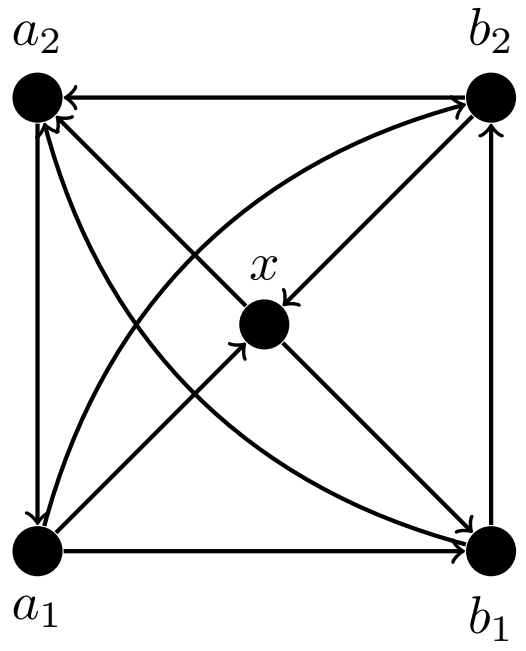
\begin{figure}[hbt]
\begin{center}
  \begin{tikzpicture}[scale=1.5]
    \node[label=below:{$a_1$}, fill=black, circle] at (0, 0)(a1){};
    \node[label=above:{$a_2$}, fill=black, circle] at (0, 2)(a2){};
    \node[label=above:{$x$}, fill=black, circle] at (1, 1)(x){};
    \node[label=below:{$b_1$}, fill=black, circle] at (2, 0)(b1){};
    \node[label=above:{$b_2$}, fill=black, circle] at (2, 2)(b2){};

    \draw[->, black, thick] (a1) -- (x);
    \draw[->, black, thick] (x) -- (a2);
    \draw[->, black, thick] (a2) -- (a1);
    \draw[->, black, thick] (x) -- (b1);
    \draw[->, black, thick] (b1) -- (b2);
    \draw[->, black, thick] (b2) -- (x);
    \draw[->, black, thick] (a1) -- (b1);
    \draw[->, black, thick] (b2) -- (a2);
    \draw[->, black, thick] (a1) to[bend left=30, distance=1cm] (b2);
    \draw[->, black, thick] (b1) to[bend left=30, distance=1cm] (a2);

  \end{tikzpicture}
\end{center}
\label{fig:con}
\caption{In the process of attempting to realize a tournament with two different spanning very connected components, one containing the $3$-cycle $a_1a_2x$ and one containing the $3$-cycle $b_1b_2x$.}
\end{figure}

    Let $b_1b_2x = b$ be viewed as a vertex of the strong line graph $SL(H_2) = S$. Suppose inductively that for a positive integer $k$, it is the case that for every hyperedge $e \in V(S)$ with $d_S(b,e) < k$ (here $d_S(z_1,z_2)$ is the length of a shortest path in $S$ between vertices $z_1$ and $z_2$) and every $v$ a vertex contained in $e$, we have $a_1v, va_2 \in A(T)$. Then we claim that also for every hyperedge $f \in V(S)$ with $d_S(b,f) = k$ and $w$ a vertex contained in $f$, we have $a_1w, wa_2 \in A(T)$. The base case of distance $0$ is proved by the above.

    Let $f \in V(S)$ be such that $d_S(b,f) = k$, achieved by a path $b, f_1, \dots, f_{k-1}, f_k = f$. Then $f \cap f_{k-1} = \{t_1,t_2\}$, where $t_1$ and $t_2$ are vertices with $a_1t_1, a_1t_2, t_1a_2, t_2a_2 \in A(T)$ by induction. Let $w$ be the third vertex of $f$, and suppose without loss of generality that $t_1t_2w \in c_3(T)$.

    Suppose $wa_1 \in A(T)$. Then $wa_1t_2 \in c_3(T)$, but this contradicts that $t_1t_2w \in E(H_2)$, $a_1a_2t_2 \in E(H_1)$, and that $H_1$ and $H_2$ are disjoint. Therefore, we must have $a_1w \in A(T)$. 

    Analogously, if $a_2w \in A(T)$, then $t_1a_2w \in c_3(T)$, contradicting $t_1t_2w \in E(H_2)$ and $a_1a_2t_1 \in E(H_1)$, so we must have $wa_2 \in A(T)$.

    Therefore, it is impossible for $a_1$ (or $a_2$) to be contained in a vertex of $SL(H_2)$, since it would need to be in a hyperedge at a finite distance $d$ from $b_1b_2x$, which is impossible since it is an in-neighbour (or out-neighbour) of every vertex in a hyperedge at distance $d-1$ from $b_1b_2x$. Thus, $H_2$ is not spanning, a contradiction.

\end{proof}

Now, the following is an immediate consequence of the previous two lemmas.

\begin{cor}\label{cor:uniquemax}
    Given a tournament $T$ and a vertex $x \in T$, among all maximal very connected $3$-subgraphs of $c_3(T)$ containing $x$, there is a \textbf{unique} choice $H$ with maximal vertex set.
\end{cor}

We also can now refine Corollary \ref{cor:primevc} to one of our key results.

\newtheorem*{thm:firsttheorem}{Theorem \ref{thm:uniqueprime}}
\begin{thm:firsttheorem}
     In a prime tournament $T$ with at least three vertices, $c_3(T)$ consists of a single very connected component, and this component is spanning.
\end{thm:firsttheorem}

\begin{proof}
    This follows immediately from Corollary \ref{cor:primevc} and Lemma \ref{lem:twospan}.
\end{proof}

The above theorem is crucial to our efficient algorithm for detecting realizable $3$-graphs in Section 3, as it verifies that if $H$ is a prime $3$-graph that is realizable and we fix the direction of some arc in a hyperedge to construct a realization, this propagates and determines the direction of all arcs with both endpoints contained in a hyperedge of $H$. Thus, conversely, if $H$ is a prime $3$-graph and this propagation does not determine the direction of all arcs with both endpoints contained in hyperedges, then $H$ is not realizable.

We conclude this section by noting that the above results give us a natural way to decompose a tournament into disjoint very connected components.

\begin{lemma}
Given a tournament $T$, we may find disjoint maximal very connected $3$-subgraphs $H_1, \dots, H_k$ of $c_3(T)$ such that 

\begin{itemize}
    \item $V(T)$ is partitioned by the $V(H_i)$.
    \item The tournament $T/\{V(H_1),\dots,V(H_k)\}$ is transitive (equivalently, it has no cycles).
\end{itemize}
    
\end{lemma}

Note: there is no guarantee that all edges of $c_3(T)$ are contained in one of the $H_i$, and in general this will not be the case.

\begin{proof}
    The claim is obvious if $c_3(T)$ is itself very connected, so we assume otherwise.

    We construct the $H_i$ as follows: select any vertex $x_1 \in V(T)$. By Corollary \ref{lem:maxVCunique}, we may select $H_1$ to be a maximal very connected $3$-subgraph of $c_3(T)$ with largest possible vertex set. Note that for each other vertex $w \in V(H_1)$, we must also have that $H_1$ is the maximal very connected $3$-subgraph of $c_3(T)$ containing $w$ with largest vertex set, as otherwise we would contradict the choice of $H_1$ for $x$.

    Thus, iterating this process, it is clear that by continuing at the $i^{th}$ step to choose any vertex in $V(T) \bk \{H_1,\dots,H_{i-1}\}$ and selecting $H_i$ as above, we construct $3$-subgraphs satisfying the first bullet point above. 

    To see that they also satisfy the second, suppose otherwise, that in $T/\{H_1,\dots,H_k\}$ we have a directed cycle $h_a \rightarrow h_b \rightarrow h_c \rightarrow h_a$, where $h_i$ is the vertex formed by contracting $H_i$. Then it is easy to verify that the $3$-subgraph of $c_3(T)$ with vertex set $V(H_a) \cup V(H_b) \cup V(H_c)$ and edge set $\{\{a,b,c\} : a \in V(H_a), b \in V(H_b), c \in V(H_c)\}$ is very connected, but this contradicts the choices we made of the $H_i$ as maximal.

    The conclusion follows that $T/\{H_1,\dots,H_k\}$ has no cycles, so is transitive.
    
\end{proof}

\section{Recognizing Realizable $3$-graphs in Polynomial Time}

The goal of this section is to prove our main result: that there is a polynomial-time algorithm for determining if a $3$-graph $H$ is realizable by a tournament (and constructing such a realization if it is). By leveraging Theorem \ref{thm:strong_modules} and Theorem \ref{thm:uniqueprime}, we will be able to reduce the bulk of the problem to the case when $H$ is prime. Thus, we start by showing that there is an efficient way to determine if a $3$-graph is prime, or to return proof that it is not.

\begin{lemma}\label{lem:homsetalg}

Let $H$ be a $3$-graph. We may determine in polynomial time in $|V(H)|$ whether $H$ is prime, and if not, return a nontrivial module of $H$.

\end{lemma}

\begin{proof}
    Let $n = |V(H)|$. Let $v_1, v_2 \in V(H)$ be distinct. We claim that we can determine in polynomial time a minimal module of $H$ containing both $v_1$ and $v_2$ (recall that this exists since $V(H)$ is a module of $H$). This is sufficient to prove the lemma, as there are $O(n^2)$ pairs of distinct vertices in $H$.

    Note that a set $M \subsetneq V(H)$ of size at least $2$ can fail to be a module in exactly two ways: either there exist $h_1,h_2 \in M$ and $w \in V(H) \bk M$ such that $h_1h_2w \in E(H)$, or there exist $h_1,h_2 \in M$ and $w_1,w_2 \in V(H) \bk M$ such that $w_1w_2h_1 \in E(H)$ but $w_1w_2h_2 \notin E(H)$. With this in mind, we run the following algorithm repeatedly.
    \medskip

    \begin{algorithmic}[1]
        \State $M \gets v_1,v_2$
        \For{$w \in V(H) \bk M$ and $h_1,h_2 \in M$}
        \If{$h_1h_2w \in E(H)$}
        \State $M \gets w$
        \State Go to line 2
        \EndIf
        \EndFor
        \For{$w_1,w_2 \in V(H) \bk M$ and $h \in M$}
        \If{$w_1w_2h \in E(H)$}
        \For{$h_2 \in M$, $h_2 \neq h$}
        \If{$w_1w_2h_2 \notin E(H)$}
        \State $M \gets w_1,w_2$
        \State Go to line 2
        \EndIf
        \EndFor
        \EndIf
        \EndFor
    \end{algorithmic}

The only step of this algorithm that is nontrivial is line 12: could it be the case that $M$ only requires one of $w_1$ and $w_2$? However, that cannot be enough, as if without loss of generality we add only $w_1$ to $M$, then we still have $w_1w_2h \in E(H)$, so $w_2$ would be added to $M$ in a future iteration regardless. 

It is easy to verify that this algorithm takes polynomial time in $n$. After it terminates, if $M$ does not contain all of $V(H)$, then $M$ is a nontrivial module of $H$ and we are done. If $M = V(H)$, then there is no nontrivial module of $H$ containing $v_1$ and $v_2$, so continue running the algorithm starting with every pair of vertices in $H$. If no pair of vertices leads to the algorithm producing a nontrivial $M$, then $H$ has no nontrivial modules, so is prime.
\end{proof}

The next step is the most crucial. As noted in Section 1, based on previously mentioned results we will be able to assume that $H$ is prime and has a single spanning, very connected component, so if $H$ is realizable we can uniquely (up to reversing them all) give each arc with both endpoints in a hyperedge of $H$ a direction. We then would like to continue filling in the remaining arcs by taking advantage of the fact that we cannot create additional $3$-cycles. We will need a structural result about the sort of digraph that arises from this.

\begin{definition}\label{def:quasi-trans}

A digraph $D$ is \textbf{quasi-transitive} if whenever $a,b,c \in V(D)$ and $ab, bc \in A(D)$, then at least one of $ac$ or $ca$ is in $A(D)$.
    
\end{definition}

Quasi-transitive digraphs are relatively well-studied, largely due to an elegant decomposition theorem of Bang-Jensen and Huang which we summarize below (we only need the first part, but we provide both parts in full for exposition).

\begin{theorem}[\cite{bang-jensen}]\label{thm:quasi-transitive}
    Let $D$ be a quasi-transitive digraph.
    \begin{itemize}
    \item If $D$ is strongly connected, then $UG(D)$ (the underlying undirected graph of $D$) has at least two anticomponents. If $D_1, \dots, D_k$ are the anticomponents of $D$, then each $D_i$ is a (digraph) module, and $D / \{D_1, \dots, D_k\}$ is a (strongly connected) semi-complete digraph. Furthermore, each $D_i$ is either not strongly connected, or is a single vertex.
    \item If $D$ is not strongly connected, then the strong components of $D$ are modules. If these strong components are $D_1, \dots, D_k$, then $D/\{D_1, \dots, D_k\}$ is a transitive oriented graph.
\end{itemize}
\end{theorem}

With this theorem, we can efficiently determine when prime $3$-graphs are realizable.

\begin{lemma}\label{lem:veryconnectedpoly}

Let $H$ be a prime $3$-graph. Then we may determine in polynomial time in $|V(H)|$ whether $H$ is realizable by a tournament, and if it is, return a tournament realizing $H$.
    
\end{lemma}

\begin{proof}

Throughout this proof, let $n = |V(H)|$. We will use the result of Theorem \ref{thm:strong_modules} that a tournament $T$ is prime if and only if $c_3(T)$ is prime, so if $H$ is realizable by a tournament, it must be a prime tournament.

If $H$ is prime but has no edges, then $H$ is not realizable by a tournament unless $|V(H)| = 1$.

Otherwise, we check in polynomial time whether $H$ is very connected by adding an arbitrary edge $e \in E(H)$ to a set $C$, and checking that all other edges are reachable from it in $SL(H)$. Specifically, we run the following algorithm.
\medskip

\begin{algorithmic}[1]
        \State $C \gets e, D \gets E(H) \backslash \{e\}$
        \For{$v_1v_2v_3 \in C$ and $w_1w_2w_3 \in D$}
        \If{$|\{v_1,v_2,v_3\} \cap \{w_1,w_2,w_3\}| = 2$}
        \State{$C \gets C \cup \{w_1w_2w_3\}, D \gets D \backslash \{w_1w_2w_3\}$}
        \State Go to Line 2
        \EndIf
        \EndFor
        \State{Output $C,D$}
    \end{algorithmic}

In summary, at each step we iterate through the remaining edges of $H$ until either reaching an edge $f$ that shares two vertices with an edge in $C$, or all edges have been scanned. In the former case, add $f$ to $C$ and repeat. In the latter case, terminate. Since $C$ and $D$ both contain at most $O(n^3)$ edges at each step, and there are at most $O(n^3)$ steps, this process terminates in polynomial time.

If after the above terminates we have $D \neq \emptyset$, then $H$ has multiple very connected components, so by Theorem \ref{thm:uniqueprime}, $H$ is not realizable by a prime tournament. Otherwise, $H$ has exactly one very connected component. We may check in polynomial time whether this component is spanning (e.g. for each vertex, iterate over hyperedges until finding one containing it); if not, then as above $H$ is not realizable by a prime tournament. Otherwise, $C = E(H)$.

Next, we want to direct an arc arbitrarily within an edge of $E(H)$, and propagate throughout the very connected $H$. Let $xyz \in E(H)$ be arbitrary, and do the following.
\medskip

\begin{algorithmic}[1]
        \State $C \gets E(H) \setminus \{xyz\}, B \gets \{xy,yz,zx\}$
        \For{$v_1v_2v_3 \in C$ and $b_1b_2 \in B$}
        \If{$\{b_1,b_2\} \subseteq \{v_1,v_2,v_3\}$}
        \State{$x \gets \{v_1,v_2,v_3\} \setminus \{b_1,b_2\}$}
        \If{$xb_2 \in B$ or $b_1x \in B$}
        \State{Contradiction reached, $H$ is not realizable}
        \EndIf
        \If{$b_2x \notin B$}
        \State{$B \gets b_2x$}
        \EndIf
        \If{$xb_1 \notin B$}
        \State{$B \gets xb_1$}
        \EndIf
        \State{$C \gets C \setminus \{v_1v_2v_3\}$}
        \State Go to line 2
        \EndIf
        \EndFor
        \State{Output $B$}
    \end{algorithmic}

To summarize, we iterate through hyperedges, propagating the directed cycles. This will eventually run through all of $E(H)$ since $H$ is very connected, and it is straightforward to verify that the above runs in polynomial time. In the event this propagation forces arcs of different directions between two vertices, we are done, as $H$ cannot be realized by a tournament. There is one other possible issue at this stage: that a $3$-cycle has already been created that is not in $E(H)$. We may check if this is the case: let $V_{trip}(H)$ be the set consisting of all unordered triples of vertices of $H$. We may iterate over $V_{trip}(H) \backslash E(H)$ and triples of arcs in $B$ to check if any unwanted $3$-cycle has been created; if so, we know that $H$ is not realizable.

If not, we have determined a set $B$ of arcs on $V(H)$ such that if $H$ is realizable by a prime tournament $T$, then it is realizable by a prime tournament $T$ with $A(T)$ containing $B$. Next, we want to propagate to find further arcs that $T$ must contain, using the fact that $T$ must contain no $3$-cycles other than the ones already present in $B$. We do this as follows. 
\medskip

\begin{algorithmic}[1]
        \State{$C \gets V_{trip}(H) \setminus E(H)$, and $B$ is the output of the previous algorithm}
        \For{$v_1v_2v_3 \in C$ and $b_1b_2, c_1c_2 \in B$}
        \If{$b_2 = c_1$ and $v_1v_2v_3 = b_1b_2c_2$}
        \If{$c_2b_1 \in B$}
        \State{Contradiction reached, $H$ is not realizable}
        \ElsIf{$b_1c_2 \notin B$}
        \State{$B \gets b_1c_2$}
        \EndIf
        \State{$C \gets C \setminus \{v_1v_2v_3\}$}
        \State{Return to Line 2}
        \EndIf
        \EndFor
        \State{Output $B$}
    \end{algorithmic}

In summary, for these non-edges of $H$, whenever there are two arcs $xy$ and $yz$ in $B$, add $xz$ to $B$. If ever two vertices have an arc between them in both directions, we have shown that $H$ is not realizable by a tournament and we are done. As before we may check that this takes polynomial time, and the end result is that $D = (V(H), B)$ is a strong (because $H$ is very connected) quasi-transitive digraph with the property that if a prime tournament $T$ exists realizing $H$, then such a $T$ exists containing $D$ as a (spanning) subdigraph.

By Theorem \ref{thm:quasi-transitive}, $UG(D)$ is anti-disconnected with anticomponents $N_1, \dots, N_k$ for some $k \geq 2$. If one of the anti-components, say $N_1$, of $UG(D)$ has more than one vertex, then $N_1$ is a nontrivial module of $D$. Furthermore, since $D/\{N_1, \dots, N_k\}$ is semicomplete by Theorem \ref{thm:quasi-transitive}, there is an arc between every vertex of $N_1$ and every vertex of $V(D) \backslash N_1$. Thus, $N_1$ is still a nontrivial module in every tournament $T$ containing $D$ as a subgraph, contradicting that $T$ is a realization of the prime $3$-graph $H$. Thus, if such an anticomponent of $UG(D)$ exists, $H$ is not realizable. These anticomponents can clearly be computed in polynomial time.

If all anti-components are single vertices, $D$ is itself a semicomplete digraph. It takes polynomial time to make one more check verifying that for each pair of vertices, exactly one arc between them is present in $D$. If not, then as above $H$ is not realizable. Otherwise, $D$ itself is a prime tournament realizing $H$.
    
\end{proof}

\newtheorem*{thm:maintheorem}{Theorem \ref{thm:main_result}}
\begin{thm:maintheorem}

Let $H$ be a $3$-graph. We may determine in polynomial time if $H$ is realizable by a tournament.

\end{thm:maintheorem}

\begin{proof}
    As before let $n = |V(H)|$.
    
    By Lemma \ref{lem:homsetalg} and Lemma \ref{lem:veryconnectedpoly}, if $H$ is prime then we are done. Otherwise, applying the algorithm of Lemma \ref{lem:homsetalg} outputs a nontrivial module $M$ of $H$, and it is easy to verify that each of $H[M]$ and $H/M$ may be constructed in polynomial time. By strong induction we can determine if $H[M]$ and $H/M$, each of which has strictly fewer vertices than $H$, are realizable in polynomial time in $n$.

    If either fails to be realizable, it is straightforward to verify that $H$ cannot be realizable. Otherwise, we can combine a realization $T_1$ of $H[M]$ with a realization $T_2$ of $H/M$ to give a realization $T$ of $H$ by directing all arcs in $M$ according to $T_1$, directing all arcs nonadjacent with $M$ according to $T_2$, and for each vertex $m \in M$ and $v \in V(H) \bk M$, we direct the arc as $mv$ if and only if the arc $m'v$ is in $A(T_2)$, where $m'$ is the vertex created by contracting $M$. It is then simple to check that $T$ is indeed a realization of $H$.
    
\end{proof}

Note: The set of modules of a $3$-graph actually forms what is known as a \textit{partitive family}, as shown by Boussa{\"\i}ri et. al. \cite{boussairi2021prime}. Thus, this final part of the proof also follows from the stronger result of Habib, de Montgolfier, Mouatadid, and Zou \cite{habib_algorithmic} that we can find the modular decomposition tree for a partitive family of size $|V|$ in $O(|V|^2)$ times how hard it is to find a minimal module containing any two distinct vertices.

\section{Further Directions: The Structure of Realizable $3$-graphs}




In this chapter, we ask (and give some progress towards answering) the following question: what sorts of structures for $SL(H)$ are obstacles for being realizable? In particular, we recall from the introduction the definition of an \textit{internally realizable} $3$-graph, rewritten here using notation we have developed up to this point.

\newtheorem*{def:new_int}{Definition \ref{def:internally_realizable}}
\begin{def:new_int}

    A 3-graph $H$ is \textbf{internally realizable} if there is an oriented graph $D$ (not necessarily a tournament) such that $H = c_3(D)$.

\end{def:new_int}

The intuition here is that in Lemma \ref{lem:veryconnectedpoly}, we first place an arbitrary directed arc and try to propagate it so that every edge of $H$ contains a $3$-cycle. At this point, we have an oriented graph $D$ with $H \supseteq c_3(D)$ prior to checking equality, and then the step where we try to complete $D$ to a tournament. In order to find a structural characterization of realizable $H$ using $SL(H)$, it seems natural to split at this point, and first look for a structure in $SL(H)$ that forbids $H$ being internally realizable. To this end, we highlight a natural connection to signed graph colouring.

\subsection{Signed $3$-uniform Hypergraphs}


Let $H$ be a $3$-graph with a fixed planar drawing $\mathcal{H}$ (meaning place each $v \in V(H)$ as a point on the plane so that no three points are collinear). Given two hyperedges $e_1,e_2$ in $E(H)$ that share two vertices $u,v$ with third vertices $w_1$ and $w_2$ respectively, in $SL(H)$ we let $\varphi_{\mathcal{H}}(e_1e_2) =+1$ if $e_1$ and $e_2$ are on the opposite sides of $e$ in $\mathcal{H}$ (meaning $w_1$ and $w_2$ are on different sides of the line in the plane determined by $u$ and $v$), and we let $\varphi_{\mathcal{H}}(e_1e_2) = -1$ if $e_1$ and $e_2$ are on the same side of $e$ in $\mathcal{H}$ (meaning $w_1$ and $w_2$ are on the same side of the line through $u$ and $v$). We may view $\varphi_{\mathcal{H}}$ as a sign assignment of $E(SL(H))$. Let the corresponding signed graph be $SL(\mathcal{H}) = \varphi_{\mathcal{H}}(SL(H))$. An example is given in Figure 5.

\begin{figure}[hbt]
\begin{center}
  \begin{tikzpicture}[scale=1.5]
    
    \node[label=below:{$a$}, fill=black, circle] at (2, 0)(5){};
    \node[label=below:{$b$}, fill=black, circle] at (3, 0)(6){};
    \node[label=right:{$c$}, fill=black, circle] at (3, 1)(7){};
    \node[label=left:{$d$}, fill=black, circle] at (2, 1)(8){};
    \node[label=above:{$e$}, fill=black, circle] at (2, 2)(9){};
    \node[label=above:{$f$}, fill=black, circle] at (3, 2)(1){};

    \draw[red, thick] (8) -- (5);
    \draw[red, thick] (8) to[bend right=30] (7);
    \draw[red, thick] (5) to[bend left=20] (7);
    \draw[blue, thick] (6) -- (5);
    \draw[blue, thick] (6) -- (7);
    \draw[blue, thick] (5) to[bend right=20] (7);  
    \draw[green, thick] (8) to[bend left=30] (7);
    \draw[green, thick] (7) -- (9);
    \draw[green, thick] (8) -- (9);
    \draw[black, thick] (8) -- (7);
    \draw[black, thick] (7) -- (1);
    \draw[black, thick] (8) -- (1);

    \node[label=below:{$abc$}, fill=blue, circle] at (5, 0)(i){};
    \node[label=right:{$acd$}, fill=red, circle] at (5, 1)(ii){};
    \node[label=above:{$cde$}, fill=green, circle] at (4.5, 2)(iii){};
    \node[label=above:{$cdf$}, fill=black, circle] at (5.5, 2)(iv){};

    \draw[black, thick] (i) -- node[right]{$+$} (ii);
    \draw[black, thick] (ii) -- node[left]{$+$} (iii);
    \draw[black, thick] (ii) -- node[right]{$+$} (iv);
    \draw[black, thick] (iii) -- node[above]{$-$} (iv);
    
  \end{tikzpicture}
\end{center}
\label{fig:veryconnected}
\caption{A planar drawing $\mathcal{H}$ of the $3$-graph with edges $abc, acd, cde, cdf$, and corresponding strong line graph $SL(\mathcal{H})$.}
\end{figure}
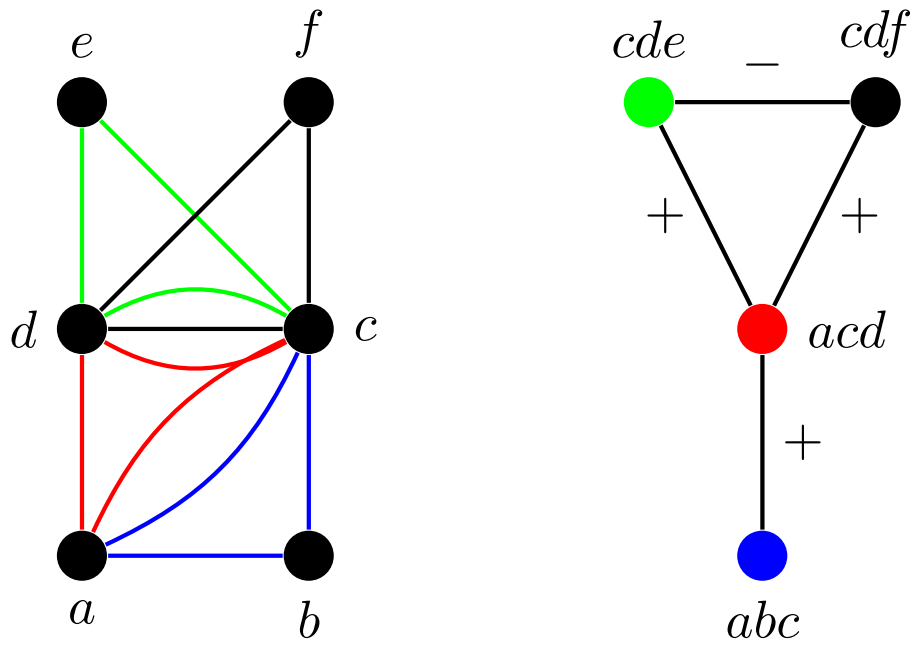

A signed graph $G$ with edge sign function $s: E(G) \rightarrow \{-1,+1\}$ is \textbf{signed $2$-colourable} if there exists a function $c: V(G) \rightarrow \{-1,+1\}$ such that if $uv \in E(G)$, then $c(u) = -s(uv)c(v)$ (so vertices have different colours across positively signed edges, and the same colour across negatively signed edges). For more information on signed graph colouring see e.g. \cite{zaslavsky1982signed}.


\newtheorem*{thm:int_real}{Theorem \ref{thm:signed_colouring}}
\begin{thm:int_real}

Let $H$ be a $3$-graph, and let $\mathcal{H}$ be any planar drawing of $H$. If $H$ is internally realizable, then $SL(\mathcal{H})$ is signed $2$-colourable.
   
\end{thm:int_real}


\begin{proof}
    Suppose $H$ is internally realizable, and let $D$ be an oriented graph with $c_3(D) = H$. Then the arcs of $D$ drawn in $\mathcal{H}$ induce an orientation of each $3$-cycle as clockwise or counterclockwise. Define a function $f: V(SL(\mathcal{H})) \rightarrow \{-1,+1\}$ by saying for each $v \in SL(\mathcal{H})$, we have $f(v) = +1$ if the corresponding $3$-cycle in $D$ is oriented clockwise, and $f(v) = -1$ if the corresponding $3$-cycle in $D$ is oriented counterclockwise. Then it is straightforward to verify that $f$ is a signed $2$-colouring of the signed graph $SL(\mathcal{H})$.
\end{proof}

An example of this construction is given in Figure 6.

\begin{figure}[hbt]
\begin{center}
  \begin{tikzpicture}[scale=1.5]
    
    \node[label=below:{$a$}, fill=black, circle] at (2, 0)(5){};
    \node[label=below:{$b$}, fill=black, circle] at (3, 0)(6){};
    \node[label=right:{$c$}, fill=black, circle] at (3, 1)(7){};
    \node[label=left:{$d$}, fill=black, circle] at (2, 1)(8){};
    \node[label=above:{$e$}, fill=black, circle] at (2, 2)(9){};
    \node[label=above:{$f$}, fill=black, circle] at (3, 2)(1){};

    \draw[red, thick] (8) -- (5);
    \draw[red, thick] (8) to[bend right=30] (7);
    \draw[red, thick] (5) to[bend left=20] (7);
    \draw[blue, thick] (6) -- (5);
    \draw[blue, thick] (6) -- (7);
    \draw[blue, thick] (5) to[bend right=20] (7);  
    \draw[green, thick] (8) to[bend left=30] (7);
    \draw[green, thick] (9) -> (7);
    \draw[green, thick] (8) -- (9);
    \draw[black, thick] (8) -- (7);
    \draw[black, thick] (7) -- (1);
    \draw[black, thick] (8) -- (1);

    \node[label=below:{$a$}, fill=black, circle] at (4, 0)(a){};
    \node[label=below:{$b$}, fill=black, circle] at (5, 0)(b){};
    \node[label=right:{$c$}, fill=black, circle] at (5, 1)(c){};
    \node[label=left:{$d$}, fill=black, circle] at (4, 1)(d){};
    \node[label=above:{$e$}, fill=black, circle] at (4, 2)(e){};
    \node[label=above:{$f$}, fill=black, circle] at (5, 2)(f){};

    \draw[->, black, thick] (d) -- (a);
    \draw[->, black, thick] (a) -- (c);
    \draw[->, black, thick] (b) -- (a);
    \draw[->, black, thick] (c) -- (b);
    \draw[->, black, thick] (e) -- (c);
    \draw[->, black, thick] (d) -- (e);
    \draw[->, black, thick] (c) -- (d);
    \draw[->, black, thick] (f) -- (c);
    \draw[->, black, thick] (d) -- (f);

    \node[label=below:{$+1$}, fill=blue, circle] at (6, 0)(i){};
    \node[label=right:{$-1$}, fill=red, circle] at (6, 1)(ii){};
    \node[label=above:{$+1$}, fill=green, circle] at (5.5, 2)(iii){};
    \node[label=above:{$+1$}, fill=black, circle] at (6.5, 2)(iv){};

    \draw[black, thick] (i) -- node[right]{$+$} (ii);
    \draw[black, thick] (ii) -- node[left]{$+$} (iii);
    \draw[black, thick] (ii) -- node[right]{$+$} (iv);
    \draw[black, thick] (iii) -- node[above]{$-$} (iv);
    
  \end{tikzpicture}
\end{center}
\label{fig:veryconnected}
\caption{A planar drawing $\mathcal{H}$ of the $3$-graph with edges $abc, acd, cde, cdf$, an oriented graph $D$ that internally realizes $\mathcal{H}$, and the corresponding signed $2$-colouring of the strong line graph $SL(\mathcal{H})$.}
\end{figure}
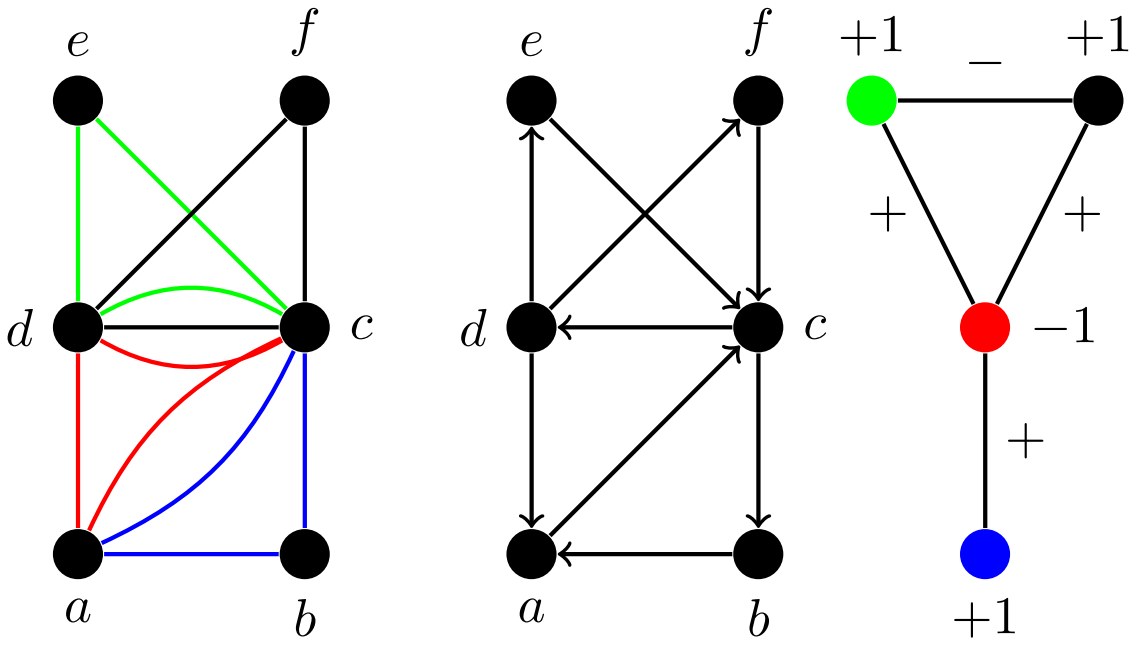

The converse does not hold. Suppose that $SL(\mathcal{H})$ is signed $2$-colourable, and let $g: V(SL(\mathcal{H})) \rightarrow \{-1,+1\}$ be such a signed $2$-colouring. Then as above, for each $v \in V(SL(\mathcal{H}))$, we may draw the arcs between the vertices of $v$ to form a clockwise $3$-cycle in $H$ if $f(v) = +1$, and otherwise draw the arcs to form a counterclockwise $3$-cycle if $f(v) = -1$. This does produce a digraph $D$ with vertex set $V(H)$, and in fact it is clear that $D$ is an oriented graph, as otherwise this would violate the signed $2$-colouring.

However, it is possible that there exist $3$-cycles in this $D$ that are not edges of $H$; that is, we may have $c_3(D) \supsetneq H$. For example, if $V(H) = \{a,b,c,d,e,f\}$, and $E(H) = \{abc, abe, acf, bde, cef, def\}$, then one example of $\mathcal{H}$ and the corresponding $SL(\mathcal{H})$ with a signed $2$-colouring is given in Figure 7. Note that any attempted realization of $H$ contains a $3$-cycle on $a,c,e$ that does not correspond to an edge of $H$.

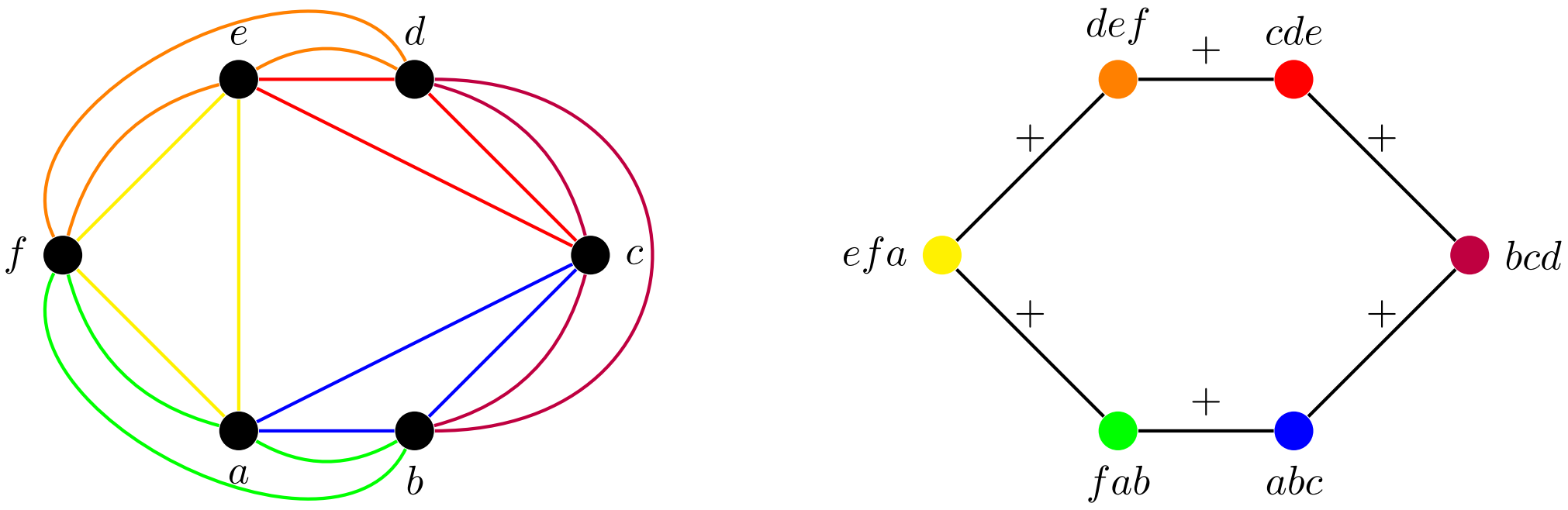
\begin{figure}[hbt]
\begin{center}
  \begin{tikzpicture}[scale=1.5]
    
    \node[label=below:{$a$}, fill=black, circle] at (1, 0)(a){};
    \node[label=below:{$b$}, fill=black, circle] at (2, 0)(b){};
    \node[label=right:{$c$}, fill=black, circle] at (3, 1)(c){};
    \node[label=above:{$d$}, fill=black, circle] at (2, 2)(d){};
    \node[label=above:{$e$}, fill=black, circle] at (1, 2)(e){};
    \node[label=left:{$f$}, fill=black, circle] at (0, 1)(f){};

    \draw[blue, thick] (a) -- (b);
    \draw[blue, thick] (a) -- (c);
    \draw[blue, thick] (b) -- (c);
    \draw[yellow, thick] (a) -- (e);
    \draw[yellow, thick] (a) -- (f);
    \draw[yellow, thick] (f) -- (e);
    \draw[red, thick] (c) -- (d);
    \draw[red, thick] (e) -- (d);
    \draw[red, thick] (c) -- (e);
    \draw[orange, thick] (d) to[bend right=30] (e);
    \draw[orange, thick] (e) to[bend right=30] (f);
    \draw[orange, thick] (d) to[bend right=90] (f);
    \draw[green, thick] (b) to[bend left=30] (a);
    \draw[green, thick] (a) to[bend left=30] (f);
    \draw[green, thick] (b) to[bend left=90] (f);
    \draw[purple, thick] (b) to[bend right=30] (c);
    \draw[purple, thick] (c) to[bend right=30] (d);
    \draw[purple, thick] (b) to[bend right=90, distance=1.65cm] (d);

    \node[label=below:{$fab$}, fill=green, circle] at (6, 0)(aa){};
    \node[label=below:{$abc$}, fill=blue, circle] at (7, 0)(bb){};
    \node[label=right:{$bcd$}, fill=purple, circle] at (8, 1)(cc){};
    \node[label=above:{$cde$}, fill=red, circle] at (7, 2)(dd){};
    \node[label=above:{$def$}, fill=orange, circle] at (6, 2)(ee){};
    \node[label=left:{$efa$}, fill=yellow, circle] at (5, 1)(ff){};

    \draw[black, thick] (aa) --node[above] {$+$} (bb);
    \draw[black, thick] (cc) --node[above] {$+$} (bb);
    \draw[black, thick] (cc) --node[above] {$+$} (dd);
    \draw[black, thick] (ee) --node[above] {$+$} (dd);
    \draw[black, thick] (ee) --node[above] {$+$} (ff);
    \draw[black, thick] (aa) --node[above] {$+$} (ff);
    
  \end{tikzpicture}
\end{center}
\label{fig:veryconnected}
\caption{A planar drawing $\mathcal{H}$ of the $3$-graph with edges $abc, bcd, cde, def, efa, fab$, and the corresponding signed graph $SL(\mathcal{H})$. The signed graph is clearly signed $2$-colourable; however, any oriented graph $D$ with $c_3(D) \supseteq H$ will clearly also have $ace \in E(c_3(D))$, so $H$ is not internally realizable.}
\end{figure}

\subsection{Internally Realizable vs. Realizable}

Clearly if a 3-graph $H$ is realizable, then $H$ is internally realizable. It is natural to ask if $H$ internally realizable might imply that $H$ is realizable? In this subsection, we briefly highlight some counterexamples to this question. For a simple counterexample to the question as stated: take $V(H) = \{1,2,3,4,5\}, E(H) = \{123,345\}$. This is clearly internally realizable, so suppose $T$ is a tournament realizing $H$. We may assume without loss of generality that $1 \rightarrow_T 2$ and $3 \rightarrow_T 4$. Then since $135 \notin E(H)$, $5 \rightarrow_T 1$ and similarly $2 \rightarrow_T 4$, but then the vertices $1,2,4,5$ form a directed 4-cycle in $T$, so $T$ must contain a directed 3-cycle among these vertices, so $H$ is not realizable.

More broadly, we might let $G$ be a fixed graph, and ask if when there exists an internally realizable $3$-graph $H$ such that $SL(H) \cong G$, there exists a realizable $3$-graph $H'$  such that $SL(H') \cong G$? The example above has $SL(H) \cong 2K_1$, the graph with two vertices and no edges, and there exists realizable $H'$ with $SL(H') \cong SL(H)$ (take two disjoint $3$-cycles with one out-complete to the other).

However, the above proposition is also false. Let $G = K_{1,3}$, the graph with four vertices, one of degree $3$ and three of degree $1$, and let the unique degree 3 vertex of $G$ represent the edge $abc$ of an $H$ with $SL(H) \cong G$. It is straightforward to verify that there exists $H$ such that $H$ is internally realizable, so suppose $T$ is a tournament realizing such an $H$. Without loss of generality suppose $a \rightarrow_T b \rightarrow_T c \rightarrow_T a$. All three vertices of $H$ adjacent to $abc$ are pairwise nonadjacent, so they each share a distinct arc with the directed 3-cycle $abc$. Hence we may assume $V(H) \supseteq \{a,b,c,d,e,f\}$ and $E(H) = \{abc,abd,bce,adf\}$ for vertices $d,e,f$, as in Figure 8. Then necessarily we have $e \rightarrow_T b \rightarrow_T d \rightarrow_T a \rightarrow_T f \rightarrow_T c \rightarrow_T e$. Then we must have $e \rightarrow_T d$ since otherwise $deb \in E(H)$. Similarly we may conclude $d \rightarrow_T f$ and $f \rightarrow_T e$, but now we have we have $def$ is a $3$-cycle in $T$, a contradiction. Hence if $H$ is a 3-graph such that $SL(H) \cong K_{1,3}$, then $H$ is not realizable.

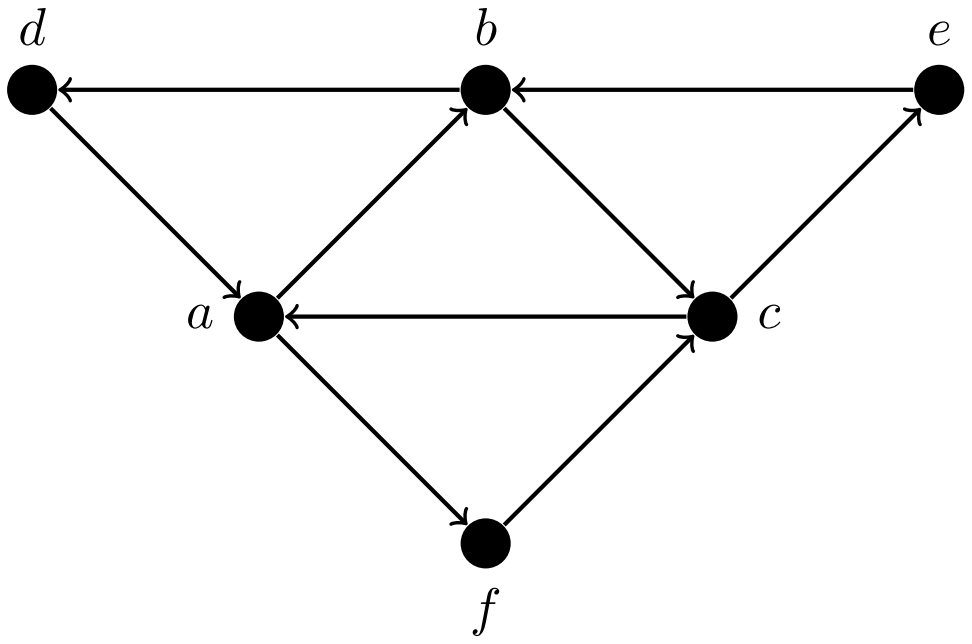
\begin{figure}[hbt]
\begin{center}
  \begin{tikzpicture}[scale=1.5]
    
    \node[label=left:{$a$}, fill=black, circle] at (1, 1)(a){};
    \node[label=above:{$b$}, fill=black, circle] at (2, 2)(b){};
    \node[label=right:{$c$}, fill=black, circle] at (3, 1)(c){};
    \node[label=above:{$d$}, fill=black, circle] at (0, 2)(d){};
    \node[label=above:{$e$}, fill=black, circle] at (4, 2)(e){};
    \node[label=below:{$f$}, fill=black, circle] at (2, 0)(f){};

    \draw[->, black, thick] (a) -- (b);
    \draw[->, black, thick] (b) -- (c);
    \draw[->, black, thick] (c) -- (a);
    \draw[->, black, thick] (b) -- (d);
    \draw[->, black, thick] (d) -- (a);
    \draw[->, black, thick] (e) -- (b);
    \draw[->, black, thick] (c) -- (e);
    \draw[->, black, thick] (a) -- (f);
    \draw[->, black, thick] (f) -- (c);

  \end{tikzpicture}
\end{center}
\label{fig:veryconnected}
\caption{An oriented graph internally realizing a $3$-graph $H$ with $SL(H) \cong K_{1,3}$. However, trying to complete this to a tournament without creating additional $3$-cycles results in a contradiction.}
\end{figure}

\section{Acknowledgments}

The authors would like to thank Sophie Spirkl for helpful discussions.

\section{AI Declaration}

No AI was used at any point to discover or write any portion of this manuscript.




\bibliographystyle{plain}
\bibliography{bib}

\end{document}